\documentclass[reqno,a4paper,11pt]{article}

\usepackage{CJK,amsmath,amsthm,dsfont,amsfonts,amssymb,fancyhdr}
\usepackage{enumerate}
\usepackage{bbm,color,soul,supertabular,longtable,verbatim,extarrows}
\usepackage{titlesec}
\usepackage{graphicx}
\usepackage{cite}
\usepackage[export]{adjustbox}
\usepackage{graphicx,multirow,bm,rotating}
\usepackage[title]{appendix} 
\usepackage{booktabs,multirow,makecell}
\usepackage{tikz}
\usepackage{verbatim}
\usepackage[noblocks]{authblk}
\usepackage{ulem}
\usepackage{cancel}
\usepackage{subfigure}
\usepackage{booktabs,multirow,makecell}
\usepackage[top=2.4cm,bottom=2.2cm,left=2.6cm,right=2cm]{geometry} 
\usepackage{hyperref}
\hypersetup{hidelinks}
\usepackage{authblk}
\usepackage{paralist}
\usepackage{tikz}
\usepackage{thm-restate}

\usetikzlibrary{arrows.meta}

\theoremstyle{definition}

\theoremstyle{plain}
\newtheorem{theorem}{Theorem}[section]        

\newtheorem{corollary}{Corollary}[section]    
\newtheorem{remark}{Remark}[section]

\newtheoremstyle{noparens}
  {}{}
  {\itshape}{}
  {\bfseries}{.}
  { }
  {\thmname{#1}\thmnumber{ #2}\mdseries\thmnote{ #3}}

\theoremstyle{noparens}

\title{\textbf{Some localization conditions for $k$-leaf-connected graphs}\thanks{This work was supported by Beijing Natural Science Foundation (Grant No. 1252010).}}

\author{
    Yuan Zhang\textsuperscript{1}, \quad  Ruichao Niu\textsuperscript{2}, \quad Min Xu\textsuperscript{1}\thanks{\hangindent=1.5em Corresponding author. \newline {\em E-mail address:} xum@bnu.edu.cn (M. Xu).} 
}

\date{}
\begin{document}
\maketitle
\vspace{-2em}

\begin{center}
    \emph{\textsuperscript{1}School of Mathematical Sciences, Beijing Normal University,} \\
    \emph{\textsuperscript{1}Key Laboratory of Mathematics and Complex Systems, Ministry of Education,} \\
    \emph{\textsuperscript{1}Beijing, 100875, China}\\
     \emph{\textsuperscript{2}College of Science, Minzu University of China,} \\
    \emph{\textsuperscript{2}Beijing, 100081, China}
\end{center}

\renewcommand\abstractname{Abstract}
\begin{abstract}
   For an integer $k \ge 2$, a graph $G=(V(G),E(G))$ is called $k$-leaf-connected if $|V(G)|>k$ and for every subset $S \subseteq V(G)$ with $|S|=k$, there exists a spanning tree $T$ of $G$ whose set of leaves is exactly $S$. A graph $G$ is $2$-leaf-connected if and only if it is Hamilton-connected. 
   Gurgel and Wakabayashi \cite{1986-Gurgel} [J. Combin. Theory Ser. B, 41 (1986) 1--16] proved that $G$ is $k$-leaf-connected if
   $d_G(u)+d_G(v)\ge n+k-1$ for every pair of nonadjacent vertices $u,v\in V(G)$. They also extended the Bondy--Chv\'atal closure theorem to $k$-leaf-connected graphs. 
   In this paper, we prove that $G$ is $k$-leaf-connected if $d_G(u)+d_G(v)\ge |N_G(u)\cup N_G(v)\cup N_G(w)|+k-1$ for every triple of vertices $u,v,w$ such that $\operatorname{dist}_G(u,v)=2$ and $w\in N_G(u)\cap N_G(v)$. We also establish a local closure theorem for $k$-leaf-connected graphs. Moreover, we show that the bounds in both main results are sharp.

\end{abstract}

\section{Introduction}
\quad\,\, Let $G=(V(G),E(G))$ be a finite simple graph with vertex set $V(G)$ and edge set $E(G)$. The order of $G$ is denoted by $|G| = |V(G)|$. 
For a vertex $u \in V(G)$, we denote by $N_G(u)$ the set of neighbors of $u$, and we denote by $d_G(u)=|N_G(u)|$ the degree of $u$ in $G$. 
The distance between two vertices $u$ and $v$ in $G$ is denoted by $\operatorname{dist}_G(u,v)$. 
For a vertex $u\in V(G)$ and a positive integer $t$, let
$M_G^t(u) = \{ v \in V(G) \mid \operatorname{dist}_G(u,v) \le t \}$ denote the $t$-neighborhood of $u$.
When no confusion can arise, the subscript $G$ is omitted.
Notably, $N_G(u)=M^1(u)\setminus\{u\}$. The ball of radius $t$ centered at $u$, which is denoted by $G_t(u)$, is the subgraph induced by $M^t(u)$. The degree of a vertex $x \in M^t(u)$ in $G_t(u)$ is denoted by $d_{G_t(u)}(x)$.
We denote by $G+uv$ and $G-uv$ the graphs obtained by adding an edge $uv \notin E(G)$ and deleting an edge $uv \in E(G)$, respectively. 
We denote the number of vertices in a subset $S \subseteq V(G)$ as $|S|$. 
We follow \cite{2008-Bondy} for the graph-theoretic terminology and notation not defined here.

A leaf of a tree $T$ is a vertex of degree one. Let $L(T)$ denote the set of leaves of $T$. 
If a tree $T$ is a subgraph of $G$ such that $V(T)=V(G)$, then we call $T$ a spanning tree of $G$.
We say that a graph $G$ is $k$-leaf-connected if $|G| > k$ and for each subset $S \subseteq V(G)$ with $|S| = k$, $G$ has a spanning tree $T$ with $L(T) = S$.

A path (cycle) in a graph $G$ is called a Hamiltonian path (Hamiltonian cycle) if it contains every vertex of $G$. A graph $G$ is said to be Hamiltonian if it contains a Hamiltonian cycle, and it is called Hamilton-connected if for every pair of distinct vertices $u,v\in V(G)$, there exists a Hamiltonian path with endpoints $u$ and $v$. Thus, $k$-leaf-connectedness is a natural generalization of Hamilton-connectedness. 
The Hamilton circuit problem is NP-complete, which has motivated extensive research on sufficient conditions for Hamiltonicity and Hamilton-connectedness as well as the more general property of $k$-leaf-connectedness.
We begin by recalling the classical Dirac-type conditions.

\begin{theorem} [Dirac \cite{1952-Dirac}]\label{Thm1.1}
Let $G$ be a graph of order $n\ge 3$. For every vertex $u\in V(G)$, if
\begin{enumerate}
\item $d_G(u)\ge \dfrac{n}{2}$, then $G$ is Hamiltonian;
\item $d_G(u)\ge \dfrac{n}{2}+1$, then $G$ is Hamilton-connected.
\end{enumerate}
\end{theorem}

Gurgel and Wakabayashi~\cite{1986-Gurgel} extended these Dirac-type
conditions to $k$-leaf-connected graphs.

\begin{theorem}[Gurgel and Wakabayashi \cite{1986-Gurgel}] \label{Thm1.2}
Let $k\ge 2$, and let $G$ be a connected graph of order $n>k$. For every vertex $u\in V(G)$, if
$$d_G(u)\ge \dfrac{n+k-1}{2},$$
then $G$ is $k$-leaf-connected.
\end{theorem}

We next recall the classical Ore-type degree-sum conditions.

\begin{theorem}[Ore \cite{1960-Ore, 1963-Ore}]\label{Thm1.3}
Let $G$ be a graph of order $n\ge 3$. For every pair of nonadjacent vertices $u,v\in V(G)$, if
\begin{enumerate}
\item $d_G(u)+d_G(v)\ge n$, then $G$ is Hamiltonian;
\item $d_G(u)+d_G(v)\ge n+1$, then $G$ is Hamilton-connected.
\end{enumerate}
\end{theorem}

Gurgel and Wakabayashi~\cite{1986-Gurgel} also obtained an Ore-type
condition for $k$-leaf-connected graphs.

\begin{theorem}[Gurgel and Wakabayashi \cite{1986-Gurgel}] \label{Thm1.4}
Let $k\ge 2$, and let $G$ be a connected graph of order $n>k$. For every pair of nonadjacent vertices $u,v\in V(G)$, if
$$d_G(u)+d_G(v)\ge n+k-1,$$
then $G$ is $k$-leaf-connected.
\end{theorem}

Finally, we recall the classical Fan-type conditions for pairs of
vertices with a distance of two.

\begin{theorem}[Fan \cite{1984-Fan}]\label{Thm1.5}
Let $G$ be a 2-connected graph of order $n\ge 3$. For any vertices $u,v\in V(G)$ with $\operatorname{dist}_G(u, v) = 2$, if $$\max\{d_G(u), d_G(v)\} \geq \frac{n}{2},$$
then $G$ is Hamiltonian.
\end{theorem}

Benhocine and Wojda~\cite{1987-Benhocine} obtained the corresponding
condition for Hamilton-connectedness.

\begin{theorem}[Benhocine and Wojda \cite{1987-Benhocine}]\label{Thm1.6}
Let $G$ be a 2-connected graph of order $n\ge 3$. For any vertices $u,v\in V(G)$ with $\operatorname{dist}_G(u, v) = 2$, if
$$\max\{d_G(u), d_G(v)\} \geq \frac{n+1}{2},$$
then $G$ is Hamilton-connected.
\end{theorem}

Maezawa, Matsubara, and Matsuda~\cite{2021-Maezawa-Matsubara-Matsuda}
extended the Fan-type condition to $k$-leaf-connectedness.

\begin{theorem}[Maezawa, Matsubara, and Matsuda \cite{2021-Maezawa-Matsubara-Matsuda}]\label{Thm1.7}
Let $k \geq 2$, and let $G$ be a $(k+1)$-connected graph of order $n>k$. For any vertices $u$ and $v$ in $G$ with $\operatorname{dist}_G(u, v) = 2$, if
$$\max\{d_G(u), d_G(v)\} \geq \frac{n + 1}{2},$$
then $G$ is $k$-leaf-connected.
\end{theorem}

Hasratian et al. \cite{1990-Asratian-1,1990-Asratian-2} established local conditions for Hamiltonicity and Hamilton-connectedness. Their key idea was to show that, under fairly general conditions, these global properties are determined by the local structure within balls of small radii.

\begin{theorem}[Hasratian and Khachatrian \cite{1990-Asratian-1}]\label{Thm1.8}
Let $G$ be a connected graph of order $n\ge 3$. For every triple of vertices $u,v,w$ with $\operatorname{dist}_G(u,v)=2$ and $w\in N_G(u)\cap N_G(v)$, if
$$d_G(u)+d_G(v)\ge |N_G(u)\cup N_G(v)\cup N_G(w)|,$$
then $G$ is Hamiltonian.
\end{theorem}

\begin{theorem}[Asratyan, Ambartsumyan, and Sarkisyan \cite{1990-Asratian-2}]\label{Thm1.9}
Let $G$ be a connected graph of order $n\ge 3$. For every triple of vertices $u,v,w$ with $\operatorname{dist}_G(u,v)=2$ and $w\in N_G(u)\cap N_G(v)$, if
$$d_G(u)+d_G(v)\ge |N_G(u)\cup N_G(v)\cup N_G(w)|+1,$$
then $G$ is Hamilton-connected.
\end{theorem}

\begin{theorem}[Asratian \cite{1994-Asratian}]\label{Thm1.10}
Let $G$ be a connected graph of order $n\ge 3$ such that
$$d_G(u)+d_G(v)\ge |N_G(u)\cup N_G(v)\cup N_G(w)|$$
for every triple of vertices $u,v,w$ with $\operatorname{dist}_G(u,v)=2$ and $w\in N_G(u)\cap N_G(v)$. Then, $G$ is Hamilton-connected if and only if $G$ is $3$-connected and $G \notin \mathcal{M}$, where $\mathcal{M} = \bigl\{ G | K_{n,n} \subseteq G \subseteq K_n \vee \overline{K_n} \bigr\}$.
\end{theorem}

Notably, Theorem \ref{Thm1.9} is a corollary of Theorem \ref{Thm1.10}, because the stronger condition $d_G(u)+d_G(v)\ge |N_G(u)\cup N_G(v)\cup N_G(w)|+1$ implies both 3-connectivity and $G \notin \mathcal{M}$ \cite{1994-Asratian}.

Motivated by Theorems~\ref{Thm1.3},~\ref{Thm1.4}, \ref{Thm1.8} and~\ref{Thm1.9}, we obtain the following local Ore-type condition for $k$-leaf-connectedness, which is our first main result.

\begin{restatable}{theorem}{localOre} \label{Thm2.1}
Let $k\ge 2$, and let $G$ be a connected graph of order $n>k$. If for every triple of vertices $u,v,w$ with $\operatorname{dist}_G(u,v)=2$ and $w\in N_G(u)\cap N_G(v)$, we have
$$d_G(u)+d_G(v)\ge |N_G(u)\cup N_G(v)\cup N_G(w)|+k-1,$$
then $G$ is $k$-leaf-connected.
\end{restatable}

Closure methods provide another important approach to Hamiltonian graph
theory. We first recall the classical closure theorem of Bondy and
Chv\'atal~\cite{1976-Bondy}.

\begin{theorem}[Bondy and Chv\'atal~\cite{1976-Bondy}]\label{Thm1.11}
Let $G$ be a graph of order $n$, and let $u$ and $v$ be nonadjacent
vertices of $G$. If
$$
d_G(u)+d_G(v)\geq n
$$
and $G+uv$ is Hamiltonian, then $G$ is Hamiltonian.
\end{theorem}

Gurgel and Wakabayashi~\cite{1986-Gurgel} extended the closure theorem
to $k$-leaf-connected graphs.

\begin{theorem}[Gurgel and Wakabayashi~\cite{1986-Gurgel}]\label{Thm1.13}
Let $k\geq 2$, and let $G$ be a connected graph of order $n>k$.
Suppose that $u$ and $v$ are nonadjacent vertices of $G$ that satisfy
$$
d_G(u)+d_G(v)\geq n+k-1.
$$
If $G+uv$ is $k$-leaf-connected, then $G$ is $k$-leaf-connected.
\end{theorem}

Hasratian and Khachatrian~\cite{1990-Asratian-1} obtained the following
local version of the Bondy--Chv\'atal closure theorem.

\begin{theorem}[Hasratian and Khachatrian~\cite{1990-Asratian-1}]\label{Thm1.12}
Let $G$ be a graph of order $n\geq 3$, and let $u,v\in V(G)$ satisfy
$\operatorname{dist}_G(u,v)=2$. If
$$
d_G(u)+d_{G_2(u)}(v)\geq |M^2(u)|
$$
and $G+uv$ is Hamiltonian, then $G$ is Hamiltonian.
\end{theorem}

We now present our second main result, namely, a local closure theorem for $k$-leaf-connected graphs.

\begin{restatable}{theorem}{localClosure}\label{Thm3.1}
Let $k\ge 2$, and let $G$ be a connected graph of order $n>k$. Let $u$ and $v$ be two vertices of $G$ with $\operatorname{dist}_G(u,v)=2$ such that 
$$d_G(u)+d_{G_2(u)}(v) \ge |M^2(u)|+k-1.$$
If $G+uv$ is $k$-leaf-connected, then $G$ is $k$-leaf-connected.
\end{restatable}

The  remainder of this paper is organized as follows.
In Section~\ref{sec2}, we prove Theorem~\ref{Thm2.1} and show that its degree bound is sharp. In Section~\ref{sec3}, we prove Theorem~\ref{Thm3.1}, which provides a local generalization of the closure theorem of Gurgel and Wakabayashi~\cite{1986-Gurgel}, and show that its degree bound is sharp.

\section{A local Ore-type condition for $k$-leaf-connected graphs}\label{sec2}

\quad\,\, 
In this section, we restate and prove our local Ore-type condition for
$k$-leaf-connectedness and show that its degree bound is sharp.

\localOre*

\begin{proof}
We prove Theorem \ref{Thm2.1} by induction on $k$. For the base case $k = 2$, the statement holds by Theorem \ref{Thm1.9} (the corollary of Theorem \ref{Thm1.10}).
We assume that for integer $k \geq 3$, the result holds for $k-1$. Now we prove that if for every triple of vertices $u,v,w$ with $\operatorname{dist}_G(u,v)=2$ and $w\in N_G(u)\cap N_G(v)$, we have
$d_G(u)+d_G(v)\ge |N_G(u)\cup N_G(v)\cup N_G(w)|+k-1$,
then $G$ is $k$-leaf-connected. 

Consider any subset $S = \{s_1, s_2, \dots, s_k\} \subseteq V(G)$ with $|S| = k$, and let $S' = \{s_1, s_2, \dots, s_{k-1}\}$.
According to the induction hypothesis, the family $ \mathcal{T} = \{T|T\text{ is a spanning tree of }G\text{ with }L(T)=S'\} $ is nonempty.
Among all the trees in $\mathcal{T}$, we choose a tree $T^*$ such that $d_{T^*}(s_k)$ is minimized: 
i.e., $d_{T^*}(s_k) \le d_{T}(s_k)$ for every tree $T \in \mathcal{T}$.
By the choice of $T^*$, we know that the vertex $s_k$ is not a leaf of $T^*$.
We then define $N_{T^*}(s_k) = \{u_1, u_2, \dots, u_t\}$ with $2\le t\le k-1$. 
We may assume without loss of generality that $d_{T^*}(u_1) \ge 2$ for $n>k$.
Let $T_i$ be the component of $T^* - \{s_k\}$ that contains the vertex $u_i$, and define $S_i = S \cap L(T_i)$ for each $i = 1, 2, \dots, t$. 
We prove the result according to the two cases below.

\vspace{0.2cm}
\noindent\textbf{Case 1: $u_1u_2\in E(G)$.}

\vspace{0.2cm}
\noindent\textbf{Subcase 1.1: $t = 2$.}

In this subcase, we construct a spanning tree $T' = T^* + u_1u_2 - s_ku_2$, which satisfies $L(T') = S$. The proof is complete.

\vspace{0.2cm}
\noindent\textbf{Subcase 1.2: $t \ge 3$.}

We consider the spanning tree $T' = T^* + u_1u_2 - s_ku_2$. The tree $T'$ satisfies $L(T') = S'$ and $d_{T'}(s_k) = d_{T^*}(s_k) - 1 < d_{T^*}(s_k)$, which contradicts the minimality of $d_{T^*}(s_k)$.

\vspace{0.2cm}
\noindent\textbf{Case 2: $u_1u_2\notin E(G)$.}

In this case, we consider the triple of vertices $u_1, s_k, u_2$ satisfying the conditions of the theorem. 

If there exists a vertex $w_i \in T_i \setminus S_i$ such that $w_i \in N_G(u_1) \cap N_G(u_2)$ for some $i \in \{1,2,\dots,t\}$, we proceed as follows. For $t = 2$, we construct the desired spanning tree $T' = T^* + u_{3-i} w_i - s_k u_{3-i}$, which satisfies $L(T') = S$ and completes the proof. For $t \ge 3$, we construct $T' = T^* + u_2 w_i - s_k u_2$ when $i = 1$, and $T' = T^* + u_1 w_i - s_k u_1$ when $i = 2,\dots,t$. In either case, we have $L(T') = S'$ and $d_{T'}(s_k) = d_{T^*}(s_k) - 1 < d_{T^*}(s_k)$, thus contradicting the minimality of $d_{T^*}(s_k)$. Next, we assume that $\big( N_G(u_1) \cap N_G(u_2) \big) \subseteq S$.

Consequently, for $t \ge 2$, we have
\begin{equation}\label{E1}
\begin{aligned}
d_G(u_1)+d_G(u_2)  &= |N_G(u_1)\cup N_G(u_2)| + |N_G(u_1)\cap N_G(u_2)|\\
&\le |N_G(u_1)\cup N_G(u_2)| + k. 
\end{aligned}
\end{equation}

On the other hand, by applying the hypothesis of Theorem \ref{Thm2.1} to the triple $u_1, s_k, u_2$, we obtain
\begin{equation}\label{E2}
\begin{aligned}
d_G(u_1)+d_G(u_2) &\ge |N_G(u_1)\cup N_G(u_2)\cup N_G(s_k)| + k - 1 \\
&\ge |N_G(u_1)\cup N_G(u_2)| + |\{u_1,u_2\}| + k - 1 \\
&= |N_G(u_1)\cup N_G(u_2)| + k + 1.
\end{aligned} 
\end{equation}

Inequalities \eqref{E1} and \eqref{E2} contradict each other.

Therefore, we can construct a spanning tree $T'$ with $L(T') = S$ in all the cases, which completes the induction step.
\end{proof}

Indeed, the lower bound in Theorem \ref{Thm2.1} is sharp. We provide an example in Remark \ref{rem1}.

\begin{figure}[htbp]
\centering
\scalebox{0.8}{
\begin{tikzpicture}[
    scale=1.10,
    vertex/.style={circle, fill=black, inner sep=1.7pt},
    edge/.style={black, line width=0.45pt},
    every node/.style={font=\small}
]

\draw[edge] (0,0) circle (1.70);

\node[vertex] (v) at (0,2.25) {};
\node[right] at (0.12,2.25) {$v$};

\node[vertex] (v1) at (-1.05,0.75) {};
\node[below] at (-1.05,0.65) {$v_1$};

\node[vertex] (v2) at (-0.55,0.75) {};
\node[below] at (-0.55,0.65) {$v_2$};

\node at (0.05,0.75) {$\cdots$};

\node[vertex] (vk) at (0.95,0.75) {};
\node[below] at (0.95,0.65) {$v_k$};

\node[vertex] (vk1) at (-1.15,-0.95) {};
\node[above left] at (-0.8,-0.88) {$v_{k+1}$};

\node[vertex] (vk2) at (-0.40,-0.95) {};
\node[above right] at (-0.75,-0.88) {$v_{k+2}$};

\node at (0.20,-0.95) {$\cdots$};

\node[vertex] (vn1) at (1.05,-0.95) {};
\node[above] at (1.05,-0.88) {$v_{n-1}$};

\draw[edge] (v) -- (v1);
\draw[edge] (v) -- (v2);
\draw[edge] (v) -- (vk);

\node at (0,-0.05) {$K_{n-1}$};

\end{tikzpicture}
}
\caption{Graph $G$ in Remark~\ref{rem1}.}
\label{F1}
\end{figure}
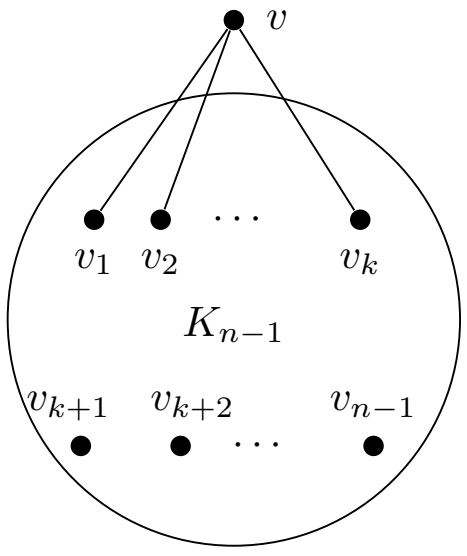

\begin{remark}\label{rem1}
For $2 \le k < n$, we consider a graph $G$  obtained by taking a complete graph on $n-1$ vertices $v_1, \dots, v_{n-1}$, and adding an extra vertex $v$ that is adjacent to $v_1, \dots, v_k$ (see Figure \ref{F1}).
For any triple $u, v, w$ with $\operatorname{dist}_G(u, v) = 2$ and $w \in N_G(u) \cap N_G(v)$, one can verify that necessarily $u \in \{v_{k+1}, \dots, v_{n-1}\}$, $w \in \{v_1, \dots, v_k\}$, and $v$ is the extra vertex. For such a triple, we have
$$
d_G(u) + d_G(v) = n + k - 2 = |N_G(u) \cup N_G(v) \cup N_G(w)| + k - 2.
$$
Nevertheless, $G$ is not $k$-leaf-connected. For $S = \{v_1, v_2, \dots, v_k\}$, there is no spanning tree $T$ of $G$ such that $L(T) = S$. 
Thus, the lower bound in Theorem \ref{Thm2.1} is tight.
\end{remark}

We recall that Theorem~\ref{Thm1.4} states that if $d_G(u)+d_G(v)\geq n+k-1$
for every pair of nonadjacent vertices $u,v\in V(G)$, then $G$ is
$k$-leaf-connected. In Remark~\ref{rem2}, we present an example in which
Theorem~\ref{Thm2.1} applies, whereas the global degree-sum condition in
Theorem~\ref{Thm1.4} fails.

\begin{figure}[htbp]
\centering
\scalebox{0.85}{
\begin{tikzpicture}[
    scale=1.25,
    vertex/.style={circle, fill=black, inner sep=1.7pt},
    edge/.style={black, line width=0.45pt},
    dashededge/.style={black, dashed, line width=0.45pt},
    every node/.style={font=\small}
]

\draw[edge] (0,0) circle (1.25);

\node[vertex] (x) at (-2.15,1.20) {};
\node[above] at (-2.15,1.28) {$x$};

\node[vertex] (y) at (2.15,1.20) {};
\node[above] at (2.15,1.28) {$y$};

\draw[edge] (x) -- (-0.75,0.45);
\draw[edge] (x) -- (-0.75,-0.35);

\draw[edge] (y) -- (0.75,0.45);
\draw[edge] (y) -- (0.75,-0.35);

\draw[dashededge] (0,1.25) -- (0,-1.26);

\node[font=\large] at (0,-0.1) {$\vee$};

\node at (-0.48,-0.08) {$A_1$};
\node at (0.48,-0.08) {$A_2$};

\node at (0,-1.55) {$K_{2k+2}$};

\end{tikzpicture}
}
\caption{Graph $G$ in Remark~\ref{rem2}.}
\label{F2}
\end{figure}
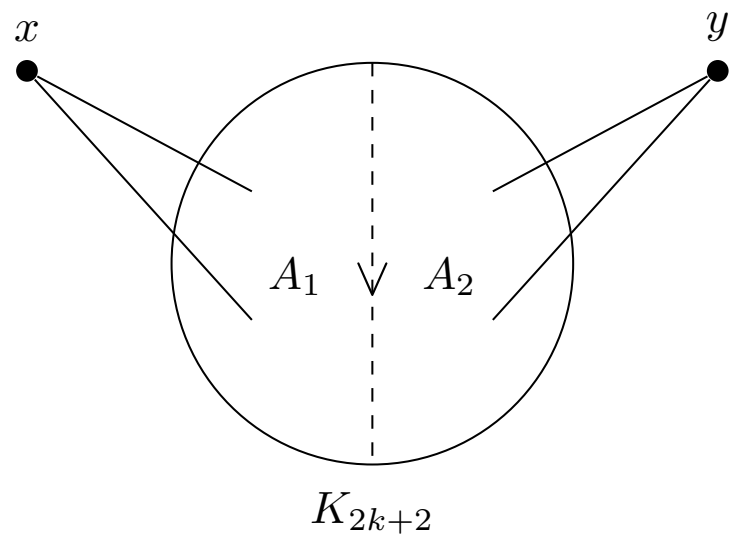

\begin{remark}\label{rem2}
For $2 \le k < n$, we consider a $k$-leaf-connected graph $G$ on $n=2k+4$ vertices (see Remark~\ref{rem3} for a proof of the $k$-leaf-connectedness). Let $A_1\cong K_{k+1}$ and $A_2\cong K_{k+1}$ be two disjoint complete graphs. We take their join $A_1\vee A_2\cong K_{2k+2}$. Afterward, we add two extra vertices $x$ and $y$ that are adjacent to all the vertices of $A_1$ and $A_2$, respectively, but are not adjacent to each other (see Figure \ref{F2}).
For any triple of vertices $u,v,w$ with $\operatorname{dist}_G(u,v)=2$ and $w\in N_G(u)\cap N_G(v)$, the only possibilities are $u=x$, $v\in A_2$ and $w\in A_1$ (or symmetrically, $u=y$, $v\in A_1$ and $w\in A_2$).
Then, we have
$$d_G(u)+d_G(v)=3k+3=|N_G(u)\cup N_G(v)\cup N_G(w)|+k-1.$$ Therefore, the local condition holds with equality.
However, the global condition fails for all $k\ge 2$ because the nonadjacent pair $x,y$ satisfies $$d_G(x)+d_G(y)=2k+2 < n+k-1 = 3k+3.$$ 
Hence, $G$ satisfies the conditions of Theorem \ref{Thm2.1} but does not satisfy the condition of Theorem \ref{Thm1.4}, thus demonstrating that Theorem \ref{Thm2.1} properly extends Theorem \ref{Thm1.4}.
\end{remark}

\begin{figure}[htbp]
	\centering
	\includegraphics[width=1\textwidth]{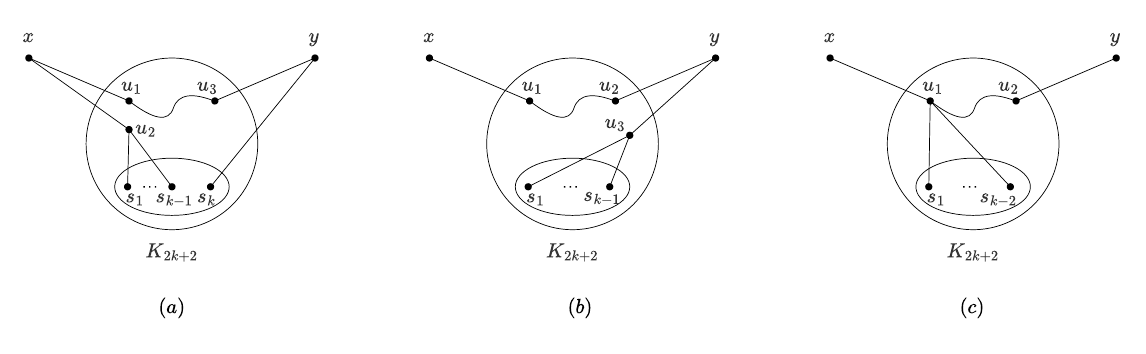}
	\caption{Spanning tree $T$ of $G$ with $L(T) = S$ in three cases.}\label{F3}
\end{figure}

\begin{remark}\label{rem3}
We consider any subset $S = \{s_1, s_2, \dots, s_k\} \subseteq V(G)$ with $|S| = k$. We construct a spanning tree $T$ of $G$ with $L(T) = S$ by considering three cases according to $|\{x, y\} \cap S|$.
  
\noindent(1) $|\{x, y\} \cap S| = 0$: Without loss of generality, we assume that $|V(A_1) \setminus S| \ge 2$ and  $|V(A_2) \setminus S| \ge 1$.
Then there exist $u_1, u_2 \in V(A_1) \setminus S$ and $u_3 \in V(A_2) \setminus S$ such that $xu_1, xu_2, yu_3$ in $T$. Let $u_2$ connect to $s_1, \dots, s_{k-1}$ and let $y$ connect to $s_k$. Finally, we consider a path between $u_1$ and $u_3$ that spans all the vertices except $x, y, u_2$ and $S$. 
Thus, $L(T) = S$ (see Figure \ref{F3}($a$)).

\noindent(2) $|\{x, y\} \cap S| = 1$: Without loss of generality, we assume that $x \in S$ and $y \notin S$. Let $S=\{s_1, s_2, \dots, s_{k-1},x\}$. Then there exist $u_1 \in V(A_1) \setminus S $ and $u_2, u_3 \in V(A_2) \setminus S$ such that $u_1x, u_2y, u_3y$ in $T$.
Let $u_3$ connect to $\{s_1, s_2, \dots, s_{k-1}\}$.
Finally, we consider a path between $u_1$ and $u_2$ that spans all the vertices except $y, u_3$ and $S$.
Thus, $L(T) = S$ (see Figure \ref{F3}($b$)).

\noindent(3) $|\{x, y\} \cap S|=2$: Let $S=\{s_1, s_2, \dots, s_{k-2},x,y\}$. There exist $u_1 \in V(A_1) \setminus S$ and $u_2\in V(A_2) \setminus S$ such that $u_1x, u_2y$ in $T$.
Let $u_1$ connect to $\{s_1, s_2, \dots, s_{k-2}\}$.
Finally, we consider a path between $u_1$ and $u_2$ that spans all the vertices except $S$.
Hence, $L(T)=S$ (see Figure \ref{F3}($c$)).
\end{remark}

\section{Local closure theorem for $k$-leaf-connected graphs}\label{sec3}

\quad\,\,
In this section, we restate and prove our local closure theorem for $k$-leaf-connected graphs and show that its degree bound is sharp.

 \localClosure*

\begin{proof}
We prove this theorem by contradiction. We assume, to the contrary, that $G$ is not $k$-leaf-connected. Then there exists a set $S\subseteq V(G)$ with $|S|=k$ such that $G$ has no spanning tree whose leaf set is $S$.
If $G+uv$ is $k$-leaf-connected, where $\operatorname{dist}_G(u,v)=2$, 
then the family $\mathcal{T} = \{T| T\text{ is a spanning tree of }G+uv\text{ with }L(T)=S\}$ is nonempty.
Among all the trees in $\mathcal{T}$, we choose a tree $T$ such that $d_{T}(u)$ is as large as possible, 
i.e., $d_{T}(u) \ge d_{T'}(u)$ for every tree $T' \in \mathcal{T}$.
If $uv\notin E(T)$, then $T$ is a desired spanning tree of $G$. Thus we assume that $uv\in E(T)$.
Let $T_1$ be the component of $T - uv$ that contains $u$ and $T_2 = T - V(T_1)$. 
Now, we regard $T_1$ and $T_2$ as rooted trees with roots $u$ and $v$, respectively.

We first consider the component $T_1$.
Let $$A=\{x\in V(T_1): ux\in E(G)\setminus E(T_1)\}$$ and
$$B=N_T(u)\cap V(T_1).$$
Then, we have
$$N_G(u) \cap V(T_1) = A \cup B, \quad A \cap B = \emptyset.$$
For each $x\in A$, let $x^-$ denote the unique neighbor of $x$ in $T_1$ that satisfies $\operatorname{dist}_{T_1}(u,x^-)<\operatorname{dist}_{T_1}(u,x)$. 
Let $$C=\{x^-:x\in A\}.$$ 
Because $ux\notin E(T_1)$ for every $x\in A$, we have $x^-\neq u$. Thus, $u\notin C$.

Next, we show that $|C|=|A|$. If $A=\emptyset$, then $C=\emptyset$. Thus, we assume that $A\neq\emptyset$.
We suppose that there are two distinct vertices $x_1,x_2\in A$ such that
$x_1^-=x_2^-$. Then $T'=T+ux_1-x_1x_1^-$ is a spanning tree of $G+uv$ with $L(T')=S$, and
$d_{T'}(u)>d_T(u)$,
which contradicts the choice of $T$. Therefore, distinct vertices of $A$ have distinct corresponding vertices in $C$; hence, $|C|=|A|$.

Moreover, we claim that
$$C\subseteq \bigl(M^2(u)\cap V(T_1)\bigr) \setminus N_G(v).$$
Indeed, for any $x^-\in C$, $x\in A$ such that $xx^-\in E(T_1)$. Then, $\operatorname{dist}_G(u,x^-)\leq 2$, and hence $x^-\in M^2(u)\cap V(T_1)$.
If $x^-v\in E(G)$, we construct the tree $T'=T+ux+x^-v-uv-xx^-$. Then, $T'$ is a spanning tree of $G$ with $L(T')=S$ and $uv\notin E(T')$, which contradicts the choice of $S$.
Therefore, 
\begin{equation}\label{E3}
\begin{split}
|N_G(v)\cap M^2(u)\cap V(T_1)|
&= |M^2(u)\cap V(T_1)| - |\bigl(M^2(u)\cap V(T_1)\bigr) \setminus N_G(v)| \\
&\leq |M^2(u)\cap V(T_1)|-|C|-|\{u\}| \\
&= |M^2(u)\cap V(T_1)|-|A|-1,
\end{split}
\end{equation}
where the second inequality holds because $u\in M^2(u)\cap V(T_1)$, $ u\notin C$ and $uv\notin E(G)$.

We now consider the component $T_2$. Let
$$R=N_G(u)\cap V(T_2).$$
For each $w\in R\setminus S$, we choose one neighbor of $w$, which is denoted by $w^+$ in $T_2$ such that $\operatorname{dist}_{T_2}(v,w)<\operatorname{dist}_{T_2}(v,w^+)$.
Such a vertex exists because $w\notin S=L(T)$. Let $$D=\{w^+:w\in R\setminus S\}.$$
Clearly, $v\notin D$. Moreover, if $w_1,w_2\in R\setminus S$ are distinct, then $w_1^+\neq w_2^+$. Hence,
$$|D|= |R\setminus S|=|R|-|R\cap S|.$$

Next, we claim that
$$D\subseteq \bigl(M^2(u)\cap V(T_2)\bigr) \setminus N_G(v).$$
Indeed, for any $w^+\in D$, choose $w\in R\setminus S$ such that $ww^+\in E(T_2)$. Because $uw\in E(G)$, we have $w^+\in M^2(u)\cap V(T_2)$. 
If $vw^+\in E(G)$, then $T'=T+uw+vw^+-uv-ww^+$
is a spanning tree of $G$ with $L(T')=S$ and $uv\notin E(T')$, which is a contradiction. 
Therefore,
\begin{equation}\label{E4}
\begin{split}
|N_G(v)\cap M^2(u)\cap V(T_2)|
&= |M^2(u)\cap V(T_2)| - |\bigl(M^2(u)\cap V(T_2)\bigr) \setminus N_G(v)| \\
&\leq |M^2(u)\cap V(T_2)|-|D|-|\{v\}| \\
&=|M^2(u)\cap V(T_2)|-|R|+|R\cap S|-1,
\end{split}
\end{equation}
where the second inequality holds because $v\in M^2(u)\cap V(T_2)$, $ v\notin D$ and $uv\notin E(G)$.

By the definitions of $A$, $B$ and $R$, we have $d_G(u)=|A|+|B|+|R|$. By applying \eqref{E3} and \eqref{E4}, we obtain
\begin{align}
d_{G_2(u)}(v)
&=|N_G(v)\cap M^2(u)\cap V(T_1)|
  +|N_G(v)\cap M^2(u)\cap V(T_2)| \notag\\
&\leq \bigl(|M^2(u)\cap V(T_1)|-|A|-1\bigr) + \bigl(|M^2(u)\cap V(T_2)|-|R|+|R\cap S|-1\bigr) \notag\\
&=|M^2(u)|-(|A|+|R|)+|R\cap S|-2 \notag\\
&=|M^2(u)|-d_G(u)+|B|+|R\cap S|-2.
\label{E5}
\end{align}
We distinguish two cases according to the value of $|B|$.

\noindent\textbf{Case 1: $|B|=0$.}

In this case, $T_1=\{u\}$; thus, $u$ is a leaf of $T$ and
$u\in S$. Therefore, $|R\cap S|\leq k-1$.
From \eqref{E5}, we obtain the following:
\begin{align*}
d_{G_2(u)}(v)
&\leq |M^2(u)|-d_G(u)+|R\cap S|-2\\
&\leq |M^2(u)|-d_G(u)+(k-1)-2\\
&= |M^2(u)|-d_G(u)+k-3.
\end{align*}

\noindent\textbf{Case 2: $|B|\geq 1$.}

For $|B|\ge1$, the vertex $u$ has $|B|$ neighbors in $T_1$; then, $T_1$ contains at least $|B|$ leaves of the tree $T$. Hence, $|R\cap S|\leq k-|B|$.
By \eqref{E5}, we obtain that
\begin{align*}
d_{G_2(u)}(v)
&\leq |M^2(u)|-d_G(u)+|B|+|R\cap S|-2\\
&\leq |M^2(u)|-d_G(u)+|B|+k-|B|-2\\
&\leq |M^2(u)|-d_G(u)+k-2.
\end{align*}

Thus, in all the cases, we have
$$d_{G_2(u)}(v)\leq |M^2(u)|-d_G(u)+k-2,$$
which contradicts the local degree condition of Theorem \ref{Thm3.1}. Therefore, the proof is complete.
\end{proof}

\begin{corollary}\label{coro3.2}
Let $k\ge 2$, and let $G$ be a connected graph of order $n>k$. For every pair of vertices $u,v\in V(G)$ with $\operatorname{dist}_G(u,v)=2$, if $G+uv$ is $k$-leaf-connected and
$$d_G(u)+d_G(v) \ge |M^3(u)|+k-1,$$
then $G$ is $k$-leaf-connected.
\end{corollary}

\begin{proof}
Let $u,v\in V(G)$ with $\operatorname{dist}_G(u,v)=2$. Since every neighbor
of $v$ belongs to $M^3(u)$, we have
$N_G(v)\setminus N_{G_2(u)}(v)\subseteq M^3(u)\setminus M^2(u)$. Hence
$$
d_{G_2(u)}(v)
\geq d_G(v)-(|M^3(u)|-|M^2(u)|).
$$
Therefore,
\begin{align*}
d_G(u)+d_{G_2(u)}(v)
&\geq d_G(u)+d_G(v)-|M^3(u)|+|M^2(u)| \\
&\geq |M^2(u)|+k-1.
\end{align*}
The conclusion follows from Theorem~\ref{Thm3.1}.
\end{proof}

The following remark indicates that the lower bound in
Theorem~\ref{Thm3.1} is sharp.
\begin{remark}\label{rem5}
For $2\leq k\leq n-2$, let $G$ be the graph shown in
Figure \ref{F1}. We know that $G$ is not $k$-leaf-connected by Remark \ref{rem1}.
Let $u=v_{k+1}$. Afterward,
$\operatorname{dist}_G(u,v)=2$, and every vertex of $G$ is at
distance at most two from $u$. Hence, $M^2(u)=V(G)$ and $|M^2(u)|=n$.
In this situation, $G_2(u)=G$; therefore,
$$
d_G(u)+d_{G_2(u)}(v)
=(n-2)+k
=n+(k-2)
=|M^2(u)|+k-2.
$$
We next show that $G+uv$ is $k$-leaf-connected. The only nonadjacent
pairs in $G+uv$ are of the form $vv_j$, where
$k+2\leq j\leq n-1$. For each such $j$, we have
$$
d_{G+uv}(v)+d_{G+uv}(v_j)
=(k+1)+(n-2)
=n+k-1.
$$
By Theorem~\ref{Thm1.4}, we know that the graph $G_k+uv$ is
$k$-leaf-connected.
As a result, the bound in Theorem~\ref{Thm3.1} is sharp.
\end{remark}

\begin{figure}[htbp]
\centering
\begin{tikzpicture}[
    scale=2.2,
    dot/.style={circle, fill=black, inner sep=1.5pt},
    edge/.style={black, line width=0.30pt},
    extra/.style={black, line width=0.85pt}
]

\foreach \i in {0,...,10} {
    \pgfmathtruncatemacro{\labeli}{\i+1}
    \node[dot] (p\i) at ({90-360*\i/11}:1) {};
    \node[font=\scriptsize] at ({90-360*\i/11}:1.17) {$v_{\labeli}$};
}

\foreach \i in {0,...,10} {
    \pgfmathtruncatemacro{\j}{mod(\i+1,11)}
    \draw[edge] (p\i) -- (p\j);
}

\foreach \i in {0,...,10} {
    \pgfmathtruncatemacro{\j}{mod(\i+2,11)}
    \draw[edge] (p\i) -- (p\j);
}

\draw[edge] (p3) -- (p8);
\draw[edge] (p3) -- (p9);
\draw[edge] (p3) -- (p10);

\end{tikzpicture}
\caption{Graph $G$ in Remark~\ref{rem6}.}
\label{F5}
\end{figure}
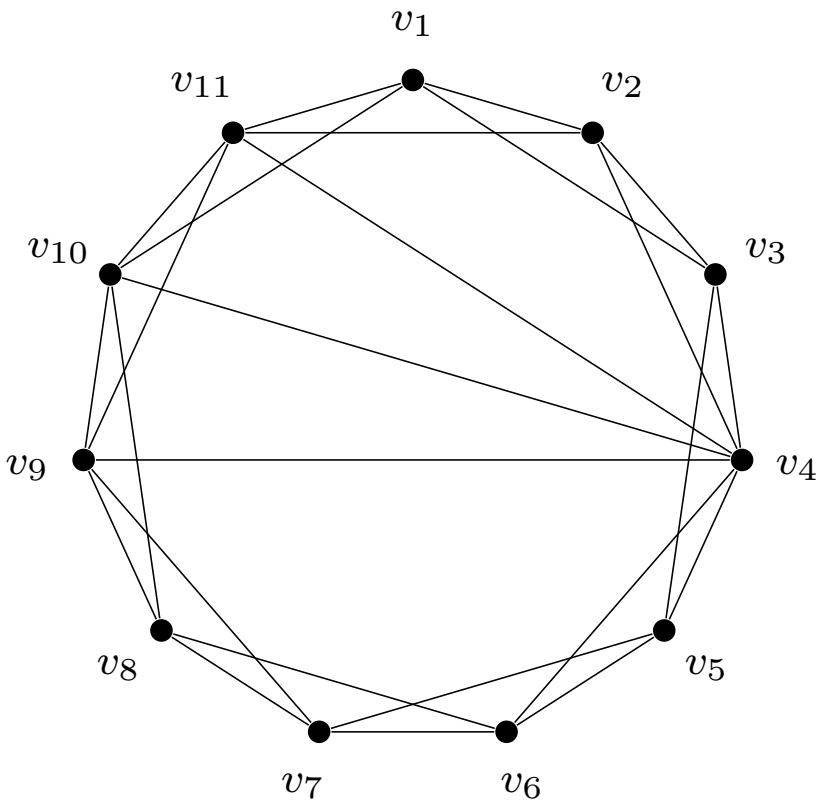

On the basis of Corollary~\ref{coro3.2}, Theorem~\ref{Thm3.1} generalizes to Theorem~\ref{Thm1.13}. The following example demonstrates that the converse does not hold.
\begin{remark}\label{rem6}
Let $k=2$, and let $G$ be the graph shown in Figure~\ref{F5}. We set
$H_0=G+v_1v_4$, $H_1=H_0+v_4v_7$, and $H_2=H_1+v_4v_8$.
In $H_2$, the vertex $v_4$ is adjacent to every other vertex, and
$H_2-v_4$ contains a Hamilton cycle. $H_2$
being $2$-leaf-connected follows immediately.

First, $\operatorname{dist}_{H_1}(v_4,v_8)=2$, 
$|M_{H_1}^2(v_8)|=9$, $d_{H_1}(v_8)=4$, and
$d_{(H_1)_2(v_8)}(v_4)=7$. Thus,
$$d_{H_1}(v_8)+d_{(H_1)_2(v_8)}(v_4)=11\geq
|M_{H_1}^2(v_8)|+2-1.$$  
Because $H_1+v_4v_8=H_2$ is
$2$-leaf-connected, Theorem~\ref{Thm3.1} implies that $H_1$ is
$2$-leaf-connected.

Next, $\operatorname{dist}_{H_0}(v_4,v_7)=2$, 
$|M_{H_0}^2(v_7)|=9$, $d_{H_0}(v_7)=4$, and
$d_{(H_0)_2(v_7)}(v_4)=6$. Hence,
$$d_{H_0}(v_7)+d_{(H_0)_2(v_7)}(v_4)=10=
|M_{H_0}^2(v_7)|+2-1.$$  
Because $H_0+v_4v_7=H_1$ is
$2$-leaf-connected, Theorem~\ref{Thm3.1}
indicates that $H_0$ is $2$-leaf-connected.

Finally, $\operatorname{dist}_G(v_1,v_4)=2$. We have
$|M_G^2(v_1)|=9$, $d_G(v_1)=4$, and
$d_{G_2(v_1)}(v_4)=6$. Therefore,
$$d_G(v_1)+d_{G_2(v_1)}(v_4)=10=|M_G^2(v_1)|+2-1.$$
Because $G+v_1v_4=H_0$ is $2$-leaf-connected,
Theorem~\ref{Thm3.1} indicates that $G$ is $2$-leaf-connected.

However, the edge $v_1v_4$ does not satisfy the degree-sum condition in Theorem~\ref{Thm1.13} because
$$d_G(v_1)+d_G(v_4)=4+7=11<12=|G|+2-1.$$
Thus, this example shows that the local closure theorem can be applied
successively even when the corresponding global degree-sum condition
fails.
\end{remark}

In fact, Theorem~\ref{Thm1.4} is a corollary of Theorem~\ref{Thm1.13}. However, this relation does not hold for the corresponding local results. The condition in Theorem~\ref{Thm2.1} does not imply that in Theorem~\ref{Thm3.1}, and conversely, the condition in Theorem~\ref{Thm3.1} does not imply that in Theorem~\ref{Thm2.1}. The following examples show that the two local conditions are incomparable.

\begin{remark}\label{rem7} 
The graph $G$ in Remark~\ref{rem6} also shows that the local closure theorem may apply even when the local Ore-type condition in Theorem~\ref{Thm2.1} fails. Indeed, $\operatorname{dist}_G(v_1,v_5)=2$, and $v_3\in N_G(v_1)\cap N_G(v_5)$. Moreover, $|N_G(v_1)\cup N_G(v_5)\cup N_G(v_3)|=9$, whereas $$ d_G(v_1)+d_G(v_5) =4+4 =8 <10 =|N_G(v_1)\cup N_G(v_5)\cup N_G(v_3)|+2-1. $$ Thus, the triple $v_1,v_5,v_3$ does not satisfy the hypothesis of Theorem~\ref{Thm2.1}. 
\end{remark}

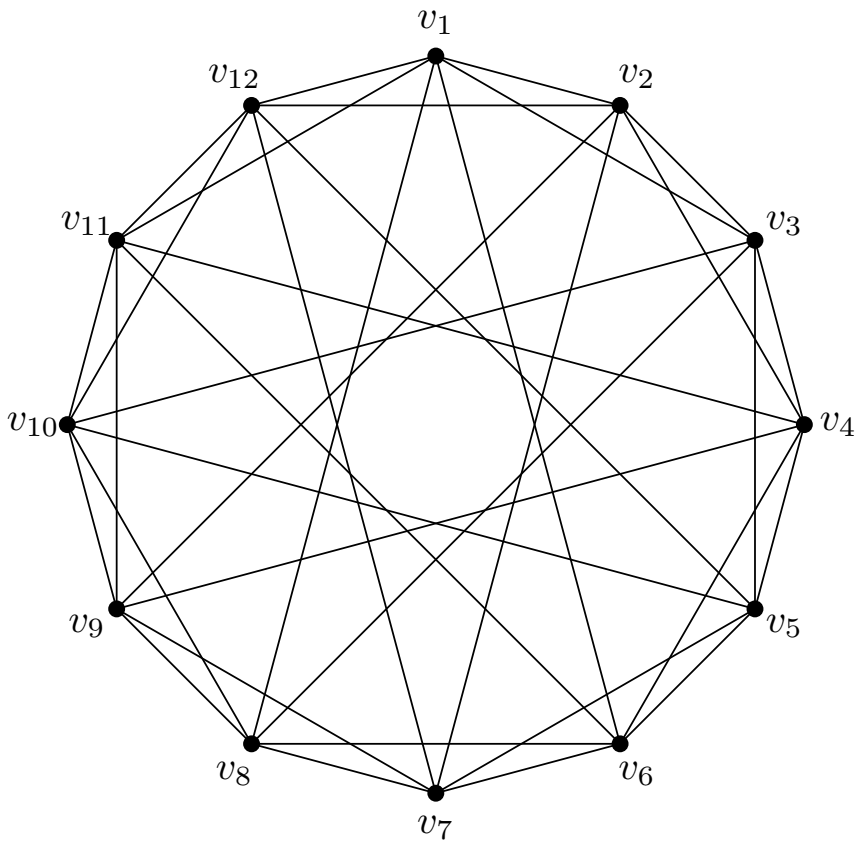
\begin{figure}[htbp]
\centering
\scalebox{0.75}{
\begin{tikzpicture}[
    dot/.style={
        circle,
        fill=black,
        inner sep=1.5pt
    },
    edge/.style={
        black,
        line width=0.45pt
    }
]

\def\radius{3.25}

\foreach \i in {0,...,11} {
    \coordinate (p\i) at ({90-30*\i}:\radius);
}

\foreach \i in {0,...,11} {
    \pgfmathtruncatemacro{\j}{mod(\i+1,12)}
    \draw[edge] (p\i) -- (p\j);
}

\foreach \i in {0,...,11} {
    \pgfmathtruncatemacro{\j}{mod(\i+2,12)}
    \draw[edge] (p\i) -- (p\j);
}

\foreach \i in {0,...,11} {
    \pgfmathtruncatemacro{\j}{mod(\i+5,12)}
    \draw[edge] (p\i) -- (p\j);
}

\foreach \i in {0,...,11} {
    \pgfmathtruncatemacro{\labeli}{\i+1}
    \node[dot] at (p\i) {};
    \node[font=\small] at ({90-30*\i}:3.55) {$v_{\labeli}$};
}

\end{tikzpicture}
}
\caption{Graph $G$ in Remark \ref{rem8}.}
\label{fig6}
\end{figure}

\begin{remark}\label{rem8}
Let $k=2$, and let $G$ be the graph shown in Figure \ref{fig6}, with
$V(G)=\{v_1,v_2,\ldots,v_{12}\}$. The graph $G$ is connected and $6$-regular, and every pair of nonadjacent vertices has a distance of two.

Notably, for every pair $u,v\in V(G)$ with
$\operatorname{dist}_G(u,v)=2$ and every
$w\in N_G(u)\cap N_G(v)$, we have
$|N_G(u)\cup N_G(v)\cup N_G(w)|=11$.
Because $G$ is $6$-regular, we obtain
$$
d_G(u)+d_G(v)
=12
=|N_G(u)\cup N_G(v)\cup N_G(w)|+2-1.
$$
Therefore, $G$ satisfies the local Ore-type condition in
Theorem~\ref{Thm2.1}.

On the other hand, $M^2(u)=V(G)$ and $G_2(u)=G$ for every $u\in V(G)$. Hence, for every
pair $u,v$ with $\operatorname{dist}_G(u,v)=2$, we obtain that
$$
d_G(u)+d_{G_2(u)}(v)
=6+6
=12
<13
=|M^2(u)|+2-1.
$$
Thus, no pair of vertices with a distance of two satisfies the local closure
condition in Theorem \ref{Thm3.1}. Hence, Theorem \ref{Thm2.1} cannot be recovered from Theorem \ref{Thm3.1}.
\end{remark}

\noindent\textbf{Funding}\quad This work was supported by the Beijing Natural Science Foundation under Grant No. 1252010.

\medskip
\noindent\textbf{Data Availability}\quad No data bases were used and no data collection was done in this work.

\section*{Declarations}

\noindent\textbf{Conflict of interest}\quad On behalf of all authors, the corresponding author states there is no conflict of interest.

\end{document}